\documentclass[ijoc,sglanonrev]{informs4}
\usepackage{eqndefns-left}
\IfFileExists{tgtermes.sty}{\RequirePackage{tgtermes}}{}
\IfFileExists{newtxtext.sty}{\RequirePackage{newtxtext}}{}
\IfFileExists{newtxmath.sty}{\RequirePackage{newtxmath}}{}
\RequirePackage{bm}
\RequirePackage{endnotes}
\usepackage{multirow}
\usepackage{xcolor}
\usepackage{tikz}
\usetikzlibrary{arrows.meta, positioning, shapes.geometric}
\usepackage{booktabs}

\newcommand{\best}{\mathrm{best}}

\newcommand{\ECproof}{EC.1}
\newcommand{\ECalg}{EC.2}
\newcommand{\ECcont}{EC.3}
\newcommand{\ECinst}{EC.4}
\newcommand{\ECdirect}{EC.5}
\newcommand{\ECparam}{EC.6}
\newcommand{\ECsens}{EC.7}
\newcommand{\ECfig}{EC.1}
\newcommand{\ECtime}{EC.9}

\OneAndAHalfSpacedXII

\usepackage{algorithm}
\usepackage{algpseudocode}

\usepackage{natbib}
 \bibpunct[, ]{(}{)}{,}{a}{}{,}%
 \def\bibfont{\small}%

\EquationsNumberedThrough

\TheoremsNumberedThrough
\ECRepeatTheorems

\makeatletter
\renewcommand{\theARTICLEABSTRACT}{%
  \HOOKb
  \vspace*{18pt}
  \begin{minipage}[t]{\textwidth}\parindent1em
    \ABSfont
    \noindent\theABSTRACT\endgraf
    \vskip5pt
    \theFUNDING
    \theKEYWORDS
    \theSUBJECTCLASS
    \theAREAOFREVIEW
    \theMSCCLASS
    \theORMSCLASS
    \if@BLINDREV\else\theHISTORY\fi
    \noindent\hrulefill
  \end{minipage}%
  \vspace*{0pt}
}
\makeatother

\begin{document}

\RUNAUTHOR{Wang, Tang, and Minner}

\RUNTITLE{Iterative Decision-Based Scenario Reduction}

\TITLE{Iterative Decision-Based Scenario Reduction for Large-Scale Two-Stage Stochastic Programs}

\ARTICLEAUTHORS{%
\AUTHOR{Qingyang Wang}
\AFF{The National Frontiers Science Center for Industrial Intelligence and Systems Optimization,
Northeastern University, Shenyang, China\\
Technical University of Munich, Germany; TUM School of Management, Department of Operations \& Technology,
Chair of Logistics and Supply Chain Management, \EMAIL{qingyang.wang@tum.de}}

\AUTHOR{Lixin Tang\textsuperscript{*}}
\AFF{The National Frontiers Science Center for Industrial Intelligence and Systems Optimization,
Northeastern University, China, \EMAIL{tanglixin@ise.neu.edu.cn}\\
\textsuperscript{*}Corresponding author}

\AUTHOR{Stefan Minner}
\AFF{Technical University of Munich, Germany; TUM School of Management, Department of Operations \& Technology,
Chair of Logistics and Supply Chain Management; Munich Data Science Institute (MDSI), \EMAIL{stefan.minner@tum.de}}
}

\ABSTRACT{Two-stage stochastic programs often require many scenarios to capture uncertainty, which can make the extensive form computationally intractable. Scenario reduction improves tractability by selecting a small representative subset of scenarios with adjusted probabilities and solving the reduced problem as a surrogate. We propose an iterative decision-based scenario reduction algorithm. Instead of a fixed pool of first-stage solutions, it maintains a compact elite set of such solutions that is refined together with the representative subset. In each iteration, the algorithm solves the reduced problem, evaluates the resulting candidate solutions over the full scenario set, and admits to the elite set those that are near optimal and mutually distinct. The recourse costs at the elite solutions define a scenario distance, which yields a computable upper bound on the evaluation error of the reduced problem over the elite set, and representative scenarios are exchanged only if this bound decreases. A sequential screening strategy discards low-quality candidates on a small scenario sample before full evaluation. The algorithm applies both when the number of representative scenarios is given and when an accuracy target is given, in which case the number is chosen by the algorithm up to a prescribed maximum. Experiments on facility location, production routing, and multicommodity network design problems with 500 scenarios show that it attains the lowest or tied-lowest cost on the full scenario set among established distribution-based and optimization-based methods in 12 of 15 configurations and is within 0.4\% of the best method otherwise, while selecting the scenarios 3.5 to 38 times faster than the optimization-based method. With 1,000 to 5,000 scenarios, it attains the lowest or tied-lowest cost in all nine configurations, and its selection time increases by less than 40\% from 500 to 5,000 scenarios, whereas that of the optimization-based method grows up to sixfold.}


\renewcommand{\theARTICLETOP}{}
\LRHSecondLine{}
\RRHSecondLine{}
\maketitle

\section{Introduction}\label{sec:intro}

Two-stage stochastic programming (2SP) is a widely used framework for decision making under uncertainty in energy systems, logistics, finance, and supply chain management \citep{birge2011,shapiro2021}. In a scenario-based 2SP model, uncertainty is represented by a discrete probability distribution supported on a finite set of scenarios. A common solution approach is sample average approximation (SAA), which draws a finite sample of scenarios, builds the corresponding deterministic extensive form, and replaces the true expectation with the sample average \citep{kleywegt2002,shapiro2013}. However, solving large-scale 2SP models remains computationally challenging. The deterministic equivalent grows with the number of scenarios because each scenario introduces its own recourse variables and constraints. Decomposition methods alleviate this difficulty by exploiting scenario separability, but they still require repeated scenario-level computations \citep{vanSlyke1969,higle1991,rockafellar1991}.

Scenario reduction addresses this challenge by replacing the original scenario set with a smaller representative subset and adjusted probabilities. Distribution-based reduction methods select scenarios according to distributional similarity, probability metrics, moment information, or other statistical features \citep{dupacova2003,kammammettu2023,zhang2022}. These methods are attractive because they are usually computationally efficient and largely independent of the underlying optimization model. However, distributional similarity does not reflect how scenarios affect the recourse decisions. For example, in production routing problems, a small increase in customer demand in a given scenario may change the delivery quantities or leave demand unmet when vehicle capacity is tight. In such problems, scenario subsets selected based on distributional similarity may yield solutions that perform poorly when evaluated on the original scenario set \citep{henrion2022,chou2023}.

Problem-driven scenario reduction methods therefore incorporate optimization information into scenario selection \citep{chou2023}. In particular, decision-based methods compare scenarios through first-stage decisions and the recourse costs that these decisions incur \citep{hewitt2022}. Computational studies show that these methods can achieve lower implementation errors and better first-stage decisions than conventional clustering, Monte Carlo sampling, and distribution-based reduction \citep{keutchayan2023,zhang2023,bertsimas2023}. However, collecting this optimization information requires an effort that grows with the number of scenarios, which is a difficulty common to these methods. Methods that compare scenarios through single-scenario solutions solve one optimization problem per scenario and evaluate every solution under all other scenarios, which requires a quadratic number of recourse evaluations \citep{hewitt2022,keutchayan2023}. Other methods approximate the expected recourse function over a pool of candidate first-stage solutions \citep{zhang2023}. The pool is selected from the solutions of the single-scenario problems, which again requires one optimization problem per scenario, and every pool solution is evaluated under all scenarios. The reported experiments involve at most $128$ and $500$ scenarios, respectively, while the stochastic programs considered in this paper have $500$ to $5{,}000$ scenarios. Moreover, the pool is fixed before the reduction, and every pool solution enters the approximation criterion with the same weight. The approximation accuracy is thus spread evenly over the pool, including solutions that are far from optimal, and the pool cannot be extended by solutions that are found during the reduction.

To address these limitations, we propose an Iterative Decision-Based Scenario Reduction (IDSR) algorithm for large-scale 2SP models. The algorithm jointly updates a representative scenario subset and a compact elite set of high-quality and mutually distinct first-stage solutions, which are obtained from the reduced problem in each iteration. Scenario similarity is measured by differences in recourse costs at the elite solutions, so the approximation accuracy is concentrated on near-optimal solutions and on the solutions that the reduced problems return. Recourse costs are computed only for candidate solutions that are generated during the reduction, whose number does not depend on the number of scenarios, and no single-scenario problem has to be solved.

The contributions of this paper are threefold. First, we develop an iterative scenario reduction framework in which the first-stage solutions used to compare scenarios are generated and updated within the reduction procedure. A compact set of high-quality, distinct solutions guides representative selection, while sequential screening limits the number of candidates requiring evaluation on the full scenario set. The framework supports two modes, based on either a prescribed subset size or an evaluation-error target. Second, we derive a computable bound on the objective evaluation error over the elite set and an extension to decisions outside the elite set that motivates the admission criteria. The bound provides an explicit error criterion for scenario selection and adaptive adjustment of the subset size. Third, we evaluate the framework on facility location, production routing, and multicommodity network design problems with up to 5,000 scenarios. The experiments show that IDSR achieves competitive full-scenario objective values with substantially lower scenario-selection times than the optimized scenario reduction method of \citet{zhang2023}, and that its selection time grows by less than $40\%$ when the number of scenarios increases from $500$ to $5{,}000$, whereas that of the benchmark grows up to sixfold.

\section{Literature Review}\label{sec:lit}

\subsection{Solution Methods for Large-Scale Stochastic Programs}

Two-stage stochastic programs with many scenarios are usually solved by decomposition methods, which exploit the separability of the scenario subproblems. These methods provide bounds or convergence guarantees for the full-scenario problem, and they scale to very large scenario sets when the problem is linear. The L-shaped method of \citet{vanSlyke1969} approximates the expected recourse function through cuts generated from second-stage subproblems. Progressive hedging \citep{rockafellar1991} coordinates scenario-specific decisions through augmented Lagrangian terms and converges under convexity assumptions. \citet{song2015} adaptively refine a partition of the scenarios and show that, for simple recourse, a partition whose size is independent of the number of scenarios suffices for optimality. \Citet{vanAckooij2018} integrate this approach with level decomposition and report effective performance on instances with up to $100{,}000$ scenarios. \citet{ramirez2023} aggregate Benders cuts over such partitions and find that the resulting method outperforms standard Benders implementations, in particular for very large scenario sets.

For stochastic integer programs, \citet{angulo2016} reduce the cost of the integer L-shaped method by alternating between linear programming relaxations and mixed-integer subproblems. \citet{ryan2020} use candidate-solution information to group scenarios and strengthen decomposition bounds. \citet{bertsimas2025} generate Benders cuts from sampled scenarios that remain valid for the full problem, and attain optimality gaps of $5\%$ to $7\%$ on network design instances with $100$ to $200$ nodes, compared with $16\%$ to $27\%$ for deterministic Benders schemes. Turning to heuristic approaches, \citet{pisinger2026} proposes a consensus-fixing heuristic that progressively fixes first-stage binary variables using information from independently solved scenario problems. \citet{patel2022} approximate the expected recourse function with a neural network embedded in the first-stage optimization model and find high-quality solutions within seconds on four problem classes. However, problems with integer first-stage decisions remain difficult to solve to optimality. \citet{zhang2023} report that a commercial solver, Benders decomposition, and the integer L-shaped method fail to solve facility location and production routing instances with $500$ scenarios within five hours.

\subsection{Distribution-Based Scenario Reduction}

Distribution-based scenario reduction methods select a subset of scenarios whose distribution is close to the original one. They use only the scenarios and their probabilities and are therefore independent of the optimization model and usually inexpensive. \citet{dupacova2003} formulate scenario reduction as the approximation of a discrete probability measure under Fortet--Mourier metrics, for which stability theory bounds the resulting change in the optimal value. \citet{heitsch2003} develop forward and backward reduction algorithms, including the fast forward selection method.

Subsequent work considers alternative criteria and computational procedures. \citet{kammammettu2023} use entropy-regularized optimal transport to reduce the computational burden of transport-based scenario reduction. \citet{zhang2022} minimize discrepancies in higher-order moments with a Benders decomposition algorithm, which outperforms existing reduction methods on an international portfolio selection problem. \citet{bounitsis2022} combine distribution and moment matching with copula-based sampling and clustering in a data-driven scenario generation framework. \citet{wang2016} select scenarios with a submodular coverage criterion that also determines the number of retained scenarios endogenously. However, these criteria do not depend on the objective of the stochastic program, and as \citet{keutchayan2023} point out, two problems with the same distribution are treated in the same way even if their objectives differ. Thus, a small distributional discrepancy need not translate into a small implementation error.

\subsection{Problem-Driven Scenario Reduction}

As opposed to distribution-based methods, problem-driven methods incorporate the recourse function into the selection of scenarios, with the aim of obtaining better decisions with the same number of scenarios \citep{chou2023}. Since the recourse function depends on the first-stage decision, these methods can be classified by the decisions at which they evaluate it. In a first class, \citet{henrion2022} consider all feasible decisions and relate scenario generation and reduction to a uniform approximation of the expected recourse function, which leads to a generalized semi-infinite program.

A second class of methods evaluates the recourse function at the optimal solutions of the single-scenario problems. \citet{hewitt2022} cluster scenarios by the opportunity cost of applying the solution of one scenario under another, and obtain bounds of high quality for network design and fleet planning problems under time limits. \citet{keutchayan2023} cluster scenarios by the objective values of single-scenario solutions across scenarios, and report that this outperforms clustering in the scenario space and Monte Carlo sampling on network design and facility location problems. \citet{bertsimas2023} define a problem-dependent divergence through the losses associated with transferring decisions between scenarios, which performs best relative to sampling and Wasserstein-based reduction when the reduced set contains $1\%$ to $2\%$ of the scenarios. \citet{zhuang2025} select representatives from a matrix of such costs with a mixed-integer program and report optimality gaps below $0.1\%$ for an economic dispatch problem.

A third class of methods evaluates the recourse function over a pool of first-stage solutions. \citet{prochazka2020} construct scenario trees by minimizing the discrepancy between the in-sample and out-of-sample performance of a pool of heuristic solutions. \citet{zhang2023} minimize the aggregate recourse approximation error over a fixed pool that is selected from the solutions of all single-scenario problems, and outperform sampling and distribution-based reduction by as much as $12\%$ to $14\%$ in experiments with $500$ scenarios. Their scenario assortment optimization additionally provides a lower bound on the optimal value of the full problem, which we use in our experiments.

Turning to risk-averse objectives, \citet{ipdsr2025} update the decision information during the reduction for objectives involving conditional value-at-risk, where the scenario costs at the current reduced-model solution define a mixed-integer model for updating the partition and its representatives. For higher moment coherent risk measures, \citet{he2025} remove ineffective scenarios, whose removal leaves the optimal value unchanged, because the objective value depends only on scenarios with high losses.

However, these methods are usually computationally expensive, especially when the number of scenarios is large. In the second and third classes, the decision information is collected before the reduction, typically by solving one optimization problem per scenario, so the effort grows with the number of scenarios and the size of the pool, and the criteria are not targeted at high-quality solutions. Our paper extends this literature in two ways. First, we collect the decision information during the reduction from candidate solutions of the reduced problems, so that no single-scenario problem has to be solved. This differs from methods based on single-scenario solutions \citep{hewitt2022,keutchayan2023,bertsimas2023,zhuang2025} and on a fixed solution pool \citep{prochazka2020,zhang2023}. Second, we define the distance between scenarios through recourse costs at a compact set of high-quality and mutually distinct first-stage solutions. This differs from the iterative procedure of \citet{ipdsr2025}, in which each update rests on a single solution.

\section{Problem Formulation and Scenario Reduction}\label{sec:model}

\subsection{Two-Stage Stochastic Programming}\label{subsec:2sp}

We consider a two-stage stochastic program with a finite scenario set indexed by $\Omega=\{1,\ldots,N\}$. Scenario $i\in\Omega$ corresponds to a realization $\xi^i$ of the uncertain parameters and has probability $p_i>0$, with $\sum_{i\in\Omega}p_i=1$. A first-stage decision $x\in X\subseteq\mathbb{R}^n$ is chosen before uncertainty is revealed, where $X$ incorporates the first-stage constraints, including any integrality restrictions. The full problem minimizes the full-scenario objective $F_\Omega$,
\begin{equation}\label{eq:full2sp}
\min_{x\in X}F_\Omega(x),\qquad
F_\Omega(x)=c^\top x+\sum_{i\in\Omega}p_iQ(x,\xi^i),
\end{equation}
where $c$ is the first-stage cost vector and
\begin{equation}\label{eq:recourse}
Q(x,\xi^i)=\min_{y_i\in Y(x,\xi^i)}q_i^\top y_i
\end{equation}
is the optimal recourse cost in scenario $i$. Here, $y_i$ is the second-stage decision, $q_i$ is its cost vector, and $Y(x,\xi^i)$ is the feasible recourse set determined by $x$ and $\xi^i$. Following common practice in stochastic programming \citep{birge2011,shapiro2021}, we assume that the recourse problem is feasible and attains a finite optimum for every $x\in X$ and $i\in\Omega$.

\subsection{Scenario Reduction and Implementation Error}
\label{subsec:reduction}

A reduced model is specified by a nonempty representative scenario subset $R\subseteq\Omega$ and associated probabilities $\widehat p_j\ge0$, $j\in R$, satisfying $\sum_{j\in R}\widehat p_j=1$. The reduced problem is
\begin{equation}\label{eq:reduced2sp}
\min_{x\in X}F_R(x),\qquad
F_R(x)=c^\top x+\sum_{j\in R}\widehat p_jQ(x,\xi^j).
\end{equation}

We assess the quality of a reduced model through the full-set cost of the first-stage decision it produces, that is, its objective value on the full scenario set. Let $x_R$ be a selected optimal solution of \eqref{eq:reduced2sp}, and let $x^*$ be an optimal solution of \eqref{eq:full2sp}. The loss relative to the full-model optimum is the implementation error \citep{keutchayan2023}, defined as
\begin{equation}\label{eq:ie}
IE(R)=F_\Omega(x_R)-F_\Omega(x^*)\ge0.
\end{equation}

Minimizing the implementation error directly would require solving the reduced problem of every candidate subset and evaluating the resulting decision over all scenarios in $\Omega$. This motivates surrogate criteria that guide subset selection without these computations.

\subsection{Objective Approximation over First-Stage Solutions}\label{subsec:objectiveapprox}

Objective approximation provides a surrogate criterion for scenario selection by comparing the full and reduced objective values at given first-stage decisions. For $x\in X$, define the objective evaluation error as
\begin{equation}\label{eq:evaluationerror}
\varepsilon_R(x)=|F_\Omega(x)-F_R(x)|.
\end{equation}
Note that the optimality of $x_R$ implies $F_R(x_R)\le F_R(x^*)$. Adding and subtracting these
reduced-objective values in $IE(R)$ gives

\begin{equation}\label{eq:ieevaluation}
IE(R)\le F_\Omega(x_R)-F_R(x_R)+F_R(x^*)-F_\Omega(x^*)\le\varepsilon_R(x_R)+\varepsilon_R(x^*).
\end{equation}

Since $x^*$ is generally unknown and $x_R$ depends on the candidate subset, a practical approach assesses
approximation accuracy over a finite pool of feasible first-stage solutions. With these decisions fixed, their recourse values can be computed in advance and reused across candidate subsets.

The scenario subset selection (SSS) model of \citet{zhang2023} adopts this approach using a fixed pool $\mathcal{X}^{P}\subseteq X$. For a nonnegative scenario-weight vector $w$, define $F_w(x)=c^\top x+\sum_{i\in\Omega}w_iQ(x,\xi^i)$. For a prescribed upper limit $K$ on the number of selected scenarios, SSS minimizes the aggregate evaluation error over the pool $\mathcal{X}^{P}$,

\begin{equation}\label{eq:sss}
\mathrm{SSS}(\mathcal{X}^{P},K):\quad
\min_{w\ge 0} \Bigg\{
\sum_{x\in \mathcal{X}^{P}}
|F_\Omega(x)-F_w(x)| :
\sum_{i\in\Omega}\mathbf{1}(w_i\ne 0)\le K
\Bigg\}.
\end{equation}

Since $F_\Omega$ and $F_w$ contain the same first-stage cost $c^\top x$, each term of the objective equals $\bigl|\sum_{i\in\Omega}(p_i-w_i)Q(x,\xi^i)\bigr|$, so the objective measures the aggregate absolute error in expected recourse. Constructing this objective requires recourse values for all $N|\mathcal{X}^{P}|$ solution--scenario pairs, which is costly when the scenario set or the solution pool is large. Beyond computational cost, equal weighting emphasizes average evaluation accuracy over the pool, whereas accuracy at decisions with low full-set costs is of particular interest.

\section{Iterative Decision-Based Scenario Reduction}\label{sec:idsr}
\subsection{Framework Overview}
\label{subsec:overview}

The algorithm jointly updates a representative scenario subset and a compact elite set of first-stage solutions. At iteration $t$, the reduced problem is specified by a scenario subset $R_t\subseteq\Omega$ and its aggregated probability vector $\widehat p^{\,t}=(\widehat p_j^{\,t})_{j\in R_t}$. The nonempty elite set $\mathcal{E}_t\subseteq X$ contains first-stage solutions whose recourse costs have been computed for every scenario in $\Omega$. An archive $\mathcal{A}$ stores all fully evaluated solutions obtained so far and retains their recourse values for reuse, including those of solutions outside the current elite set. We denote an incumbent by $x^{\best}\in\arg\min_{x\in\mathcal{A}}F_\Omega(x)$ and its full-scenario objective value by $F^{\best}=F_\Omega(x^{\best})$.

The framework supports two modes. In fixed budget mode, the subset size $K$ is prescribed and $|R_t|=K$. In adaptive budget mode, a relative error target $\tau>0$ and a maximum subset size $K_{\max}$ are prescribed. The algorithm adjusts $|R_t|$ within this maximum to seek an evaluation-error bound over $\mathcal{E}_t$ no greater than $\tau|F^{\best}|$.

Following initialization, each iteration generates a set of feasible first-stage candidates by solving the current reduced problem and collecting the feasible solutions stored in the solution pool of the solver. Sequential screening evaluates candidates on a fixed sample of scenarios, and those that pass screening, together with the optimal solution $x_{R_t}$ of the reduced problem, are evaluated on the full scenario set. The resulting recourse values and objective values are used to update the archive, the incumbent, and the elite set, to which $x_{R_t}$ is always admitted. The revised elite set $\mathcal{E}_{t+1}$ then provides the distance
used to update the representatives and their probabilities, yielding $(R_{t+1},\widehat p^{\,t+1})$ for the next iteration. Figure~\ref{fig:framework} summarizes the procedure.

\begin{figure}[t]
\FIGURE
{\centering
\begin{tikzpicture}[
  node distance=5.5mm and 12mm,
  box/.style={
    draw,
    rounded corners=1pt,
    align=center,
    minimum height=8mm,
    inner sep=4pt,
    font=\small,
    text width=55mm
  },
  wide/.style={
    box,
    text width=68mm
  },
  lower/.style={
    box,
    text width=68mm
  },
  dec/.style={
    draw,
    diamond,
    aspect=2.6,
    align=center,
    inner sep=1pt,
    minimum width=20mm,
    minimum height=8mm,
    font=\small
  },
  arr/.style={
    -{Latex[length=2mm,width=1.4mm]},
    line width=0.6pt,
    shorten <=0.5pt,
    shorten >=0.5pt
  }
]
\node[wide] (init)
  {Initialize seed subsets, screening sample,\\
   elite set $\mathcal{E}_0$, and weighted subset $R_0$};
\node[box, below=of init] (solve)
  {Solve the current reduced problem\\
   and collect feasible candidates};
\node[box, below=of solve] (screen)
  {Screen candidates on a fixed sample};
\node[lower, text width=78mm, below=of screen] (eval)
  {\mbox{Fully evaluate the reduced-problem solution and the}\\
   \mbox{retained candidates, update the archive and incumbent}};
\node[lower, below=of eval] (elite)
  {\mbox{Update the elite set and its scenario distance}};
\node[lower, below=of elite] (subset)
  {\mbox{Update representatives and probabilities}\\
   \mbox{under the prescribed budget or error target}};
\node[dec, below=of subset] (stop)
  {Stop?};
\node[wide, text width=92mm, below=7mm of stop] (final)
  {\mbox{Solve the final reduced problem and evaluate its solution.}\\
   \mbox{Report the subset whose solution has the lowest full-set cost.}};
\draw[arr] (init.south) -- (solve.north);
\draw[arr] (solve.south) -- (screen.north);
\draw[arr] (screen.south) -- (eval.north);
\draw[arr] (eval.south) -- (elite.north);
\draw[arr] (elite.south) -- (subset.north);
\draw[arr] (subset.south) -- (stop.north);
\draw[arr] (stop.south)
  -- node[right=1mm, font=\small] {yes} (final.north);
\coordinate (returnlane) at ([xshift=-8mm]final.west);
\draw[arr, rounded corners=2mm]
  (stop.west)
  -- node[above=1mm, pos=0.45, font=\small] {no}
     (returnlane |- stop.west)
  -- (returnlane |- solve.west)
  -- (solve.west);
\end{tikzpicture}}
{The IDSR framework.\label{fig:framework}}
{The loop ends when the incumbent no longer improves or when the iteration limit is reached.}
\end{figure}

\subsection{Multi-Seed Initialization}\label{subsec:init}

The initial scenario subsets determine the first-stage candidates used to construct the initial elite set. To avoid generating all candidates under the bias of a single reduced problem,  we generate seed subsets with three distribution-based methods that are based on different principles, namely a probability metric, clustering, and stratified sampling. The first uses forward selection under the Wasserstein distance \citep{dupacova2003}, accounting for scenario probabilities and distances. The second uses greedy medoid selection under a Euclidean distance to represent groups of nearby scenarios. The third uses stratified sampling based on the first principal component scores.

The candidates obtained from the reduced problems of the seed subsets are screened and evaluated on the full scenario set as in a regular iteration, and the fully evaluated candidates are used to construct the initial elite set $\mathcal{E}_0$ by the admission criteria of Section~\ref{subsec:elite}. We then construct the initial representative subset $R_0$ using the scenario distance defined from the recourse costs at the elite solutions.

\subsection{Decision-Based Distance and Evaluation-Error Bound}
\label{subsec:distance}

We compare scenarios through differences in recourse costs at the elite solutions. For the current elite set $\mathcal{E}_t$, we define the scenario distance as
\begin{equation}\label{eq:dE}
d_t(i,j)=\max_{x\in\mathcal{E}_t}
|Q(x,\xi^i)-Q(x,\xi^j)|,
\qquad i,j\in\Omega.
\end{equation}
The distance $d_t(i,j)$ bounds the absolute change in recourse cost when scenario $i$ is replaced by $j$ at any elite solution.

For a candidate representative set $R\subseteq\Omega$, the smallest such replacement bound for scenario $i$ is $\min_{j\in R}d_t(i,j)$, and aggregating these bounds with the original scenario probabilities gives
\begin{equation}\label{eq:G}
G_t(R)=\sum_{i\in\Omega}p_i\min_{j\in R}d_t(i,j).
\end{equation}

To obtain the probabilities of the reduced scenario set, we assign each scenario $i$ to a nearest representative $a(i)\in\arg\min_{j\in R}d_t(i,j)$. Each representative $j\in R$ receives probability
$\widehat p_j=\sum_{i\in\Omega,\,a(i)=j}p_i$, following the aggregation rule used in distance-based scenario reduction \citep{dupacova2003,heitsch2003}.

\begin{proposition}\label{prop:distortion}
Let $R\subseteq\Omega$ be nonempty, with assignments and probabilities based on $d_t$. For every $x\in\mathcal{E}_t$, $\varepsilon_R(x)\le G_t(R)$.
\end{proposition}

\begin{proof}{Proof.}
Fix $x\in\mathcal{E}_t$. The first-stage costs cancel, and probability
aggregation gives
\[
F_\Omega(x)-F_R(x)
=\sum_{i\in\Omega}p_i
\bigl[Q(x,\xi^i)-Q(x,\xi^{a(i)})\bigr].
\]
Taking absolute values and applying the triangle inequality yields
\[
\varepsilon_R(x)
\le\sum_{i\in\Omega}p_i
|Q(x,\xi^i)-Q(x,\xi^{a(i)})|
\le\sum_{i\in\Omega}p_i d_t(i,a(i))
=G_t(R).\Halmos
\]
\end{proof}

For a fixed elite set, reducing $G_t(R)$ tightens a common upper bound on the objective evaluation error at all elite solutions. Once recourse costs at the elite solutions have been computed,
$G_t(R)$ can be evaluated for different subsets without solving their reduced problems or performing additional recourse evaluations.

\subsection{Elite Set Construction and Update}
\label{subsec:elite}

The elite set plays two roles in the evaluation-error bound $G_t(R)$. It specifies the decisions at which the bound holds, and it determines the value of the bound through the distance $d_t$. Enlarging the set brings these roles into conflict. An additional elite solution extends the bound to one more decision. However, $d_t$ is a maximum over the elite solutions, so the addition cannot decrease any scenario distance and hence cannot decrease $G_t(R)$ for any subset $R$. The bound may then weaken at every elite solution, and in adaptive budget mode more representatives may be needed to meet the error target. At the same time, the elite solutions must differ from one another. The distance \eqref{eq:dE} separates two scenarios only if some elite solution has different recourse costs under them, so similar elite solutions add evaluations without adding information about the scenarios.

We therefore apply three admission criteria, referred to as the quality, separation, and novelty criteria, to each candidate that has been obtained from a reduced problem and evaluated on the full scenario set. The criteria keep the elite set compact and ensure that the admitted candidates are competitive and informative. Throughout, $\mathcal{E}$ denotes the solutions retained at the current point of an update.

The quality criterion admits a candidate only if it belongs to
\begin{equation}\label{eq:levelset}
X_\delta=\{x\in X\mid
F_\Omega(x)\le F^{\best}+\delta|F^{\best}|\},
\end{equation}
where $\delta>0$ is a relative cost tolerance.

The separation and novelty criteria are based on a bound for decisions outside the elite set. For $x\in X$, let $v_x=(Q(x,\xi^1),\ldots,Q(x,\xi^N))\in\mathbb{R}^N$ denote the vector of recourse costs of $x$ over all scenarios.

\begin{proposition}\label{prop:represent}
Let $R\subseteq\Omega$ be nonempty, with assignments and probabilities based on $d_t$. Let $x\in X$ and suppose
$v_x=\sum_{z\in\mathcal{E}_t}\beta_zv_z+r$
for some coefficients $\beta_z\in\mathbb{R}$ and some $r\in\mathbb{R}^N$. Then
$\varepsilon_R(x)\le\|\beta\|_1G_t(R)+2\|r\|_\infty$.
\end{proposition}

The proof is given in Section~\ECproof\ of the online supplement. In words, the evaluation error at a decision outside the elite set is bounded by the error at the elite solutions plus a residual that measures how well the recourse cost vectors of the elite solutions represent that of the decision. A candidate whose recourse cost vector is already well represented therefore adds little to the elite set. This result motivates the two remaining criteria, which correspond to representation by a single elite solution and by all elite solutions.

The separation criterion rejects a candidate that is close to an elite solution in the decision space. Let $d_X(x,z)=\|x-z\|_1$ denote the distance between two decisions, which equals the Hamming distance for binary first-stage variables. If the recourse cost of every scenario is Lipschitz continuous in the decision with constant $L$ with respect to $d_X$, representing $v_x$ by $v_z$ for an elite solution $z$ gives $\|r\|_\infty\le Ld_X(x,z)$, and hence $\varepsilon_R(x)\le G_t(R)+2Ld_X(x,z)$. This condition holds for linear recourse problems with complete recourse, where $Q(\cdot,\xi^i)$ is piecewise linear \citep{birge2011}. A candidate is admitted only if $\min_{z\in\mathcal{E}}d_X(x,z)\ge\rho_t$. We set the threshold $\rho_t$ so that the two terms of this bound are equal at distance $\rho_t$. Since $L$ is not known, it is estimated from the archive as
\begin{equation}\label{eq:Lhat}
\widehat L=
\max_{i\in\Omega}
\max_{\substack{x,x'\in\mathcal{A}\\x\ne x'}}
\frac{|Q(x,\xi^i)-Q(x',\xi^i)|}{d_X(x,x')},
\end{equation}
and the threshold is
\begin{equation}\label{eq:radiuscalibration}
\rho_t=\frac{G_t(R_t)}{2(1+\eta)\widehat L},
\end{equation}
where $\eta>0$ inflates the empirical estimate. The threshold shrinks as $G_t(R_t)$ decreases, so closer decisions become admissible as the scenario subset improves.

The novelty criterion rejects a candidate whose recourse cost vector $v_x$ is nearly a linear combination of the vectors $v_z$ of the elite solutions. Such a candidate can be far from every elite solution in the decision space and is not detected by the separation criterion. We measure the part of $v_x$ that these vectors do not represent by the projection residual
\begin{equation}\label{eq:residual}
r(x)=v_x-\Pi_{\mathcal{E}}v_x,
\end{equation}
where $\Pi_{\mathcal{E}}$ is the orthogonal projection onto $\mathrm{span}\{v_z\mid z\in\mathcal{E}\}$, computed using an incremental QR factorization. A candidate is admitted only if $\|r(x)\|_2>\varepsilon_r$, where $\varepsilon_r>0$ is the novelty tolerance.

In every update of the elite set, the optimal solution $x_{R_t}$ of the current reduced problem is always admitted and is never removed. A reduced-problem solution with a high full-set cost indicates scenarios whose recourse costs the current subset underestimates, and keeping it in the elite set makes the distance separate these scenarios. When the incumbent improves, the other elite solutions outside the updated set $X_\delta$ are removed. Each other new candidate is then checked successively against the quality, separation, and novelty criteria and is admitted only if it satisfies all three. The elite set contains at most $M$ solutions, where $M$ is a prescribed limit. To keep the elite set compact, we remove any other elite solution that does not attain the maximum in \eqref{eq:dE} for any scenario pair. Since the distance is a maximum over the elite solutions, this removal leaves the distance unchanged. If more than $M$ solutions remain, those that attain the maximum for the fewest scenario pairs are removed until the limit is met. All fully evaluated solutions stay in the archive, so a rejected or removed solution can still be the incumbent.

\subsection{Scenario Subset Update}\label{subsec:selection}

Given the distance induced by the current elite set, the scenario subset is chosen to make the evaluation-error bound small. To simplify notation, we omit the iteration index in this section and write $d$ for the distance defined by the current elite set, $G$ for the corresponding bound, and $R$ for the current subset. In fixed budget mode, the subset size $K$ is prescribed and the underlying problem is
\begin{equation}\label{eq:kmedoids}
\min_{R\subseteq\Omega,\,|R|=K}G(R),
\end{equation}
which is a weighted $K$-medoids problem under the distance $d$ \citep{kaufman1990}. In adaptive budget mode, the aim is the smallest subset whose bound meets a prescribed error target. Both problems are combinatorial and must be addressed in every iteration. We therefore use forward selection followed by exchanges of single representatives, which correspond to the build and swap phases of the partitioning around medoids heuristic.

The initial subset is constructed by forward selection \citep{dupacova2003,heitsch2003} under the initial distance. The first representative is the scenario $j$ that minimizes $G(\{j\})$, and each subsequent representative is the scenario whose addition decreases $G$ the most. In later iterations, the representatives of the previous iteration are retained at first. Each scenario is reassigned to its nearest representative under the updated distance, and the probability of each representative is recomputed from the scenarios assigned to it.

\subsubsection{Fixed budget mode.}\label{subsec:fixedK}

In this mode, forward selection stops once $K$ representatives have been chosen, and each later update exchanges representatives for other scenarios without changing their number. Let $e_i=\min_{j\in R}d(i,j)$ denote the assignment error of scenario $i$. Two scores identify promising exchanges. The removal score of a representative $j\in R$ is the increase in $G$ when $j$ is removed and its scenarios are reassigned to the remaining representatives,
\[
s_j=\sum_{i\in\Omega,\,a(i)=j}p_i\Bigl[\min_{l\in R\setminus\{j\}}d(i,l)-e_i\Bigr].
\]
The insertion gain of a scenario $k\notin R$ is the decrease in $G$ when $k$ is added,
\[
g_k=\sum_{i\in\Omega}p_i\max\{0,e_i-d(i,k)\}.
\]

An exchange replaces one representative by one scenario outside the subset, and the two scores indicate which replacements are likely to decrease the bound. Exchanges are therefore attempted in the order given by the scores, starting with the representative with the smallest removal score and the scenario with the largest insertion gain. An exchange is carried out only if it decreases the bound by at least an acceptance threshold $\varepsilon_G>0$, and the procedure stops when no such exchange is found.

\subsubsection{Adaptive budget mode.}\label{subsec:adaptive}

In this mode, the aim is to use as few representatives as possible, up to a maximum number $K_{\max}$, while meeting a relative error target $\tau>0$, that is,
\begin{equation}\label{eq:invariant}
G(R)\le\tau|F^{\best}|.
\end{equation}

The initial representatives are obtained by forward selection, which adds one representative at a time and stops as soon as the target is met or $K_{\max}$ representatives have been chosen. In each later iteration, the representatives are updated in two steps. First, the scenarios are reassigned and exchanges are performed as in fixed budget mode. Second, the number of representatives is adjusted. If the target is not met after the exchanges, representatives are added one at a time, each time choosing the scenario with the largest insertion gain, until the target is met or $K_{\max}$ representatives are reached. Once the target is met, representatives are removed one at a time, each time choosing the representative with the smallest removal score, as long as the target remains met after the removal. If the target is still not met with $K_{\max}$ representatives, these representatives are kept and the algorithm reports that the target was not attained. Since $G(R)$ bounds the evaluation error at every elite solution, this error is at most $\tau|F^{\best}|$ whenever the target is met.

\subsection{Sequential Screening}\label{subsec:screening}

Each reduced problem returns several candidates, and evaluating one candidate on the full scenario set requires solving $N$ recourse problems. To reduce this effort, we use a sequential screening strategy inspired by ranking and selection in simulation optimization, where inferior alternatives are screened out on an initial sample before further simulation effort is spent on them \citep{nelson2001,boesel2003}. The strategy estimates the objective value of every candidate on a small sample of scenarios and eliminates uncompetitive candidates before full evaluation.

The screening sample $\mathcal{U}\subset\Omega$ is selected at initialization by stratified sampling along the first principal component of the scenario data and is kept fixed during the run. The sample is divided into nested stages $\mathcal{U}_1\subset\cdots\subset\mathcal{U}_S=\mathcal{U}$. In stage $s$, the objective value of a candidate $x$ is estimated by
\[
\widehat F_s(x)=c^\top x+\sum_{i\in\mathcal{U}_s}\omega_{s,i}Q(x,\xi^i),
\]
where the weights $\omega_{s,i}\ge0$ sum to one over $\mathcal{U}_s$ and are the same for all candidates. Each stage requires recourse costs only for the scenarios added in that stage.

After each stage, every estimate is compared with a reference value, which is the lowest estimate among the incumbent and the candidates in that stage. A candidate is eliminated if its estimate exceeds the reference by more than a relative margin $m_s$. The margins decrease over the stages, since the estimates become more accurate as the sample grows. A prescribed number of candidates with the lowest estimates is always retained, which prevents the elimination of all candidates. During initialization, no incumbent is available and the reference is the lowest candidate estimate.

Candidates that remain after the last stage and the optimal solution of the reduced problem are evaluated on the full scenario set. Screening only determines which candidates are fully evaluated. Admission to the elite set and updates of the incumbent rely on exact full-scenario values, so the bounds of the previous sections are unaffected, although a candidate with a low full-set cost can occasionally be eliminated.

\subsection{Algorithm and Implementation}\label{subsec:termination}

The complete algorithm combines the components of the previous sections, and its pseudocode is given in Section~\ECalg. The iterations stop when the relative improvement of $F^{\best}$ does not exceed a tolerance $\nu$ over a prescribed number of consecutive iterations, or when a limit $T_{\max}$ on the number of iterations is reached. Since the representatives are updated at the end of each iteration, the reduced problem defined by the final representatives is solved once after the last iteration. Every subset for which a reduced problem has been solved, including the seed subsets, is recorded with the full-set cost of its optimal solution, and the algorithm returns the recorded subset with the lowest such cost. The reported decision is thus the solution of the reported reduced problem. The algorithm also returns the incumbent $x^{\best}$, whose full-set cost is not higher than that of the reported decision. The bound $G_t(R_t)$ holds at the elite solutions from which $R_t$ was constructed and need not hold at the reported decision, whose evaluation error is known exactly because this decision is fully evaluated.

Three features limit the dependence of the computational effort on $N$. First, the only first-stage optimization problems that the algorithm solves are reduced problems, whose size depends on the number of representatives and not on $N$. Second, the only optimization effort that grows with $N$ is the solution of recourse problems, which screening restricts to a small number of candidates per iteration. These recourse problems are independent across scenarios and are solved in parallel, and for the linear recourse problems in the experiments the previous optimal basis of a scenario provides a warm start for the dual simplex method. Third, every computed recourse cost is stored, and the updates of the elite set and of the representatives involve only arithmetic operations on the stored costs.

The framework does not require integer first-stage decisions, although our experiments consider binary ones. Only the generation of candidates and the scaling of the variables in $d_X$ depend on the type of the first-stage variables, and their adaptation to continuous variables is described in Section~\ECcont.

\section{Computational Experiments}\label{sec:experiments}

We evaluate IDSR on three classes of two-stage stochastic programs with distinct first-stage structures, namely facility location (FLP), production routing (PRP), and stochastic multicommodity network design (SND). The experiments assess the solution quality and the selection time of IDSR relative to established scenario reduction methods, the growth of the selection time with the number of scenarios, and the performance of the adaptive budget mode.
\subsection{Experimental Setup}\label{sec:exp-setup}

\subsubsection{Test problems and instances.}\label{sec:exp-instances}

We use $N=500$ scenarios in the main comparison and vary $N$ from $500$ to $5{,}000$ in the scaling experiments. Section~\ECinst\ describes the generation of the instances.

\textbf{FLP.} In the capacitated facility location problem of \citet{zhang2023}, the first-stage decision specifies which facilities to open. After demand is observed, a transportation problem determines shipments and shortages. The main instance has $200$ facilities and $300$ customers, and the scaling instance has $100$ facilities and $150$ customers.

\textbf{PRP.} In the production routing problem of \citet{zhang2023}, plant setups, customer appointments, and vehicle routes are chosen in the first stage. Production and delivery quantities, inventories, and shortages are determined in the second stage. The main instance is the published instance with one plant, $10$ customers, $3$ vehicles, and $10$ periods, and the scaling instance has $5$ periods.

\textbf{SND.} In stochastic fixed-charge multicommodity network design \citep{crainic2001,lium2009}, the first-stage decision specifies which arcs to open. A multicommodity flow problem then routes demand through the open arcs and penalizes unmet demand. Both instances have $10$ nodes, $60$ arcs, and $10$ commodities. The coefficient of variation of demand is $0.8$ in the main instance and $0.3$ in the scaling instance.

\subsubsection{Benchmarks.}\label{sec:exp-benchmarks}

We compare IDSR in fixed budget mode with four methods at the same budget of $K$ representatives.
\begin{itemize}
\item \textit{Sample average approximation (SAA).} We draw $K$ scenarios uniformly without replacement from the full scenario set and assign the probability $1/K$ to each of them.
\item \textit{Latin hypercube sampling (LHS).} We rank the scenarios by aggregate demand, divide them into $K$ equiprobable strata, and draw one scenario uniformly from each stratum \citep{mckay1979}, again with probability $1/K$.
\item \textit{Fast forward selection (FFS).} We apply the forward selection algorithm of \citet{heitsch2003} with squared Euclidean distances between demand vectors. The probability of each scenario is assigned to its nearest representative.
\item \textit{Scenario subset selection (SSS).} The method of \citet{zhang2023} selects representatives and probabilities that approximate the expected recourse function over a fixed pool of first-stage solutions. In our reimplementation, the pool is constructed from the single-scenario solutions with the greedy pooling procedure of the authors, and the pool size and the local search settings are the published ones.
\end{itemize}

Section~\ECdirect\ also compares IDSR with progressive hedging \citep{rockafellar1991} and the consensus-fixing heuristic of \citet{pisinger2026} on a separate FLP instance to assess its competitiveness with decomposition-based heuristics.

\subsubsection{Performance measures and parameter settings.}\label{sec:exp-protocol}

We measure solution quality by the full-set cost $F_\Omega(x_R)$ of the first-stage decision $x_R$ obtained from the representative set $R$ and its probabilities. For all methods, the final reduced problem has a time limit of one hour and a relative optimality gap tolerance of $10^{-4}$. The selection time is the wall-clock time required to obtain the representatives and their probabilities, including all precomputation. It excludes the solution of the final reduced problem and the full-set evaluation of its solution, which are common to all methods. SAA, LHS, and FFS select their representatives in less than one second.

All five methods share a C++ code base and use Gurobi~13.0.3. The experiments run on a Linux server with two 2.6\,GHz Intel Xeon E5-2697A v4 processors and 126\,GB of RAM, in a Docker container limited to 16 logical cores, and recourse problems are evaluated in parallel by 16 single-threaded solver instances. We use the same IDSR settings for all three classes, following a calibration on separate small FLP instances. Sections~\ECparam\ and~\ECsens\ give the parameter values and the sensitivity results.

\subsection{Solution Quality and Selection Time}\label{sec:exp-main}

We first compare IDSR with the four benchmarks on the main instances for $K\in\{10,15,20,25,30\}$. Table~\ref{tab:main} reports the full-set costs, with the best, mean, and worst cost over ten replications for SAA and LHS. The IDSR column gives $F_\Omega(x_R)$ for the decision obtained from the returned representatives, and the column IDSR$_{\best}$ gives $F_\Omega(x^{\best})$, the lowest full-set cost observed during the same run. The gap column reports $100\,(F_\Omega(x_R)-\mathrm{LB})/\mathrm{LB}$ for IDSR, where the lower bound $\mathrm{LB}$ on the optimal value of the full-scenario problem is computed with the scenario assortment optimization of \citet{zhang2023}. Table~\ref{tab:time} reports the selection times of SSS and IDSR.

\begin{table}[!t]
\centering
\caption{Full-set cost at $N=500$ and gap of IDSR to the lower bound, with the lowest cost among FFS, SSS, and IDSR in bold.}
\label{tab:main}
\small
\setlength{\tabcolsep}{3pt}
\begin{tabular}{ccccccccccccc}
\toprule
 & & \multicolumn{3}{c}{SAA} & \multicolumn{3}{c}{LHS} & \multirow{2}{*}{FFS} & \multirow{2}{*}{SSS} & \multirow{2}{*}{IDSR} & \multirow{2}{*}{\shortstack{Gap to\\LB (\%)}} & \multirow{2}{*}{IDSR$_{\best}$} \\
\cmidrule(lr){3-5}\cmidrule(lr){6-8}
Class & $K$ & best & mean & worst & best & mean & worst & & & & & \\
\midrule
\multirow{5}{*}{FLP}
 & 10 & 12,655 & 13,186 & 14,056 & 12,660 & 12,797 & 12,888 & 12,607 & \textbf{12,562} & 12,607 & 1.40 & 12,565 \\
 & 15 & 12,587 & 13,027 & 13,695 & 12,572 & 12,754 & 13,324 & 12,557 & \textbf{12,552} & 12,582 & 1.20 & 12,558 \\
 & 20 & 12,565 & 12,981 & 13,384 & 12,559 & 12,692 & 12,923 & 12,561 & \textbf{12,538} & \textbf{12,538} & 0.85 & 12,538 \\
 & 25 & 12,567 & 12,823 & 13,428 & 12,548 & 12,593 & 12,832 & 12,561 & \textbf{12,538} & \textbf{12,538} & 0.85 & 12,538 \\
 & 30 & 12,554 & 12,855 & 13,428 & 12,545 & 12,608 & 12,758 & \textbf{12,545} & \textbf{12,545} & \textbf{12,545} & 0.90 & 12,538 \\
\midrule
\multirow{5}{*}{PRP}
 & 10 & 349,876 & 353,280 & 356,853 & 349,365 & 355,678 & 366,273 & 426,640 & \textbf{349,539} & 349,565 & 0.96 & 349,298 \\
 & 15 & 348,482 & 352,660 & 360,424 & 348,328 & 352,843 & 357,119 & 426,384 & 352,297 & \textbf{351,259} & 1.45 & 351,097 \\
 & 20 & 348,758 & 352,139 & 357,338 & 348,017 & 350,535 & 352,912 & 426,331 & 349,124 & \textbf{348,552} & 0.66 & 348,276 \\
 & 25 & 348,079 & 349,789 & 353,935 & 348,435 & 350,631 & 356,217 & 426,317 & 351,265 & \textbf{349,338} & 0.89 & 348,427 \\
 & 30 & 348,017 & 349,710 & 352,115 & 348,017 & 349,440 & 352,091 & 426,320 & 351,196 & \textbf{348,724} & 0.71 & 348,334 \\
\midrule
\multirow{5}{*}{SND}
 & 10 & 128,471 & 132,390 & 142,058 & 128,255 & 132,032 & 137,991 & 130,774 & 129,682 & \textbf{126,716} & 3.49 & 126,483 \\
 & 15 & 127,758 & 130,044 & 135,822 & 127,346 & 129,010 & 131,711 & 130,267 & 127,008 & \textbf{126,483} & 3.30 & 126,387 \\
 & 20 & 126,725 & 128,394 & 130,333 & 126,387 & 128,156 & 130,259 & 128,854 & 127,450 & \textbf{126,483} & 3.30 & 126,231 \\
 & 25 & 126,725 & 127,747 & 129,837 & 126,506 & 128,049 & 130,975 & 128,854 & \textbf{126,506} & \textbf{126,506} & 3.32 & 126,387 \\
 & 30 & 126,725 & 128,163 & 130,075 & 126,387 & 127,471 & 128,930 & 129,527 & 127,364 & \textbf{126,387} & 3.22 & 126,231 \\
\bottomrule
\end{tabular}
\end{table}

\begin{table}[!t]
\centering
\caption{Selection time in seconds at $N=500$.}
\label{tab:time}
\small
\begin{tabular}{ccccccc}
\toprule
Class & Method & $K{=}10$ & $K{=}15$ & $K{=}20$ & $K{=}25$ & $K{=}30$ \\
\midrule
\multirow{2}{*}{FLP} & SSS  & 10,636 & 13,041 & 18,935 & 21,198 & 29,486 \\
                     & IDSR & 3,069 & 3,252 & 3,047 & 3,051 & 3,055 \\
\midrule
\multirow{2}{*}{PRP} & SSS  & 8,854 & 4,708 & 8,886 & 9,334 & 19,021 \\
                     & IDSR & 256 & 239 & 396 & 450 & 505 \\
\midrule
\multirow{2}{*}{SND} & SSS  & 5,593 & 5,125 & 13,590 & 9,437 & 16,797 \\
                     & IDSR & 519 & 697 & 1,343 & 1,252 & 3,012 \\
\bottomrule
\end{tabular}
\end{table}

The decisions returned by IDSR are close to optimal on all three classes. In all $15$ configurations, which combine the three classes with the five budgets, the full-set cost is less than $3.5\%$ above the lower bound, and on FLP and PRP the gap is below $1.5\%$ at every budget. On SND, the gap mainly reflects the lower bound, since the lowest cost found by any method, to which we refer as the best known cost, is still $3.1\%$ above it.

Compared with the two sampling methods, IDSR achieves a lower full-set cost than their means at every budget on all three classes. Averaged over the $15$ configurations, the cost reduction is $1.97\%$ relative to the SAA mean and $1.18\%$ relative to the LHS mean. It is largest at $K=10$ on every class, since a small sample covers the demand patterns least reliably, and Figure~\ECfig\ shows the variation across replications. For a more demanding comparison, we take the lowest cost over the ten SAA and ten LHS replications at each budget. The best decision found in a single run of IDSR improves on this benchmark in $11$ of the $15$ configurations, including every budget on FLP and SND, and is within $0.8\%$ of it in the remaining four on PRP.

Compared with the scenario reduction methods FFS and SSS, IDSR attains the lowest or tied-lowest full-set cost in $12$ of the $15$ configurations and is within $0.36\%$ of the lowest cost in the other three. SSS is particularly competitive on FLP, where it yields the lowest cost at every budget and IDSR matches it for $K\ge20$. On PRP, the two methods are within $1\%$ of each other at every budget, and on SND the cost of SSS exceeds that of IDSR by up to $2.3\%$. FFS is competitive only on FLP. Its cost exceeds that of IDSR by $1.9\%$ to $3.2\%$ on SND and by about $22\%$ on PRP. FFS compares scenarios in the demand space without reference to the cost function, so representatives that approximate the demand distribution well need not lead to good decisions. A possible explanation for the large difference on PRP is that the demand of a customer in a period is zero with probability one half (Section~\ECinst), so scenarios with similar demand vectors can require different setups and customer appointments.

In terms of selection time, IDSR has a clear advantage over SSS in all configurations. In Table~\ref{tab:time}, SSS requires between $1.3$ and $8.2$ hours, which is $3.5$ to $38$ times the selection time of IDSR, whereas IDSR requires less than $10$ minutes on PRP and less than one hour on FLP and SND. The difference stems from the mixed-integer programs that are solved. SSS solves one optimization problem per scenario to obtain the single-scenario solutions and further mixed-integer programs in its local search, whose number increases with $K$, so that its selection time at $K=30$ is two to three times that at $K=10$. In contrast, IDSR solves mixed-integer programs only for its reduced problems and evaluates exchanges of representatives from stored recourse costs. On FLP, its selection time is nearly independent of $K$ because IDSR performs at most five iterations and the reduced problem of every iteration reaches its time limit of $600$ seconds. 

\subsection{Scalability to Large Scenario Sets}\label{sec:exp-scale}

\begin{figure}[!t]
\FIGURE
{\includegraphics[width=\textwidth]{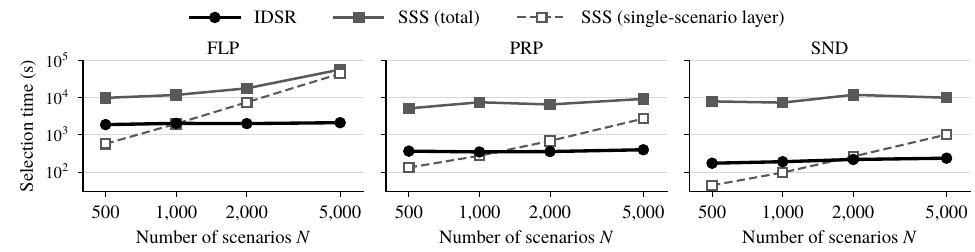}}
{Selection time versus the number of scenarios at $K=20$.\label{fig:scaling}}
{}
\end{figure}

We next vary the number of scenarios from $500$ to $5{,}000$ at $K=20$ on the scaling instances. Table~\ref{tab:scaling} reports the full-set costs of FFS, SSS, and IDSR, and Figure~\ref{fig:scaling} shows the selection times of SSS and IDSR, whose values are listed in Section~\ECtime. The dashed line in the figure is the time of the single-scenario layer of SSS, in which the single-scenario solutions are computed, and is part of its selection time.

\begin{table}[!t]
\centering
\caption{Full-set cost versus the number of scenarios at $K=20$, with the lowest cost in bold.}
\label{tab:scaling}
\small
\setlength{\tabcolsep}{5pt}
\begin{tabular}{cccccccccc}
\toprule
 & \multicolumn{3}{c}{FLP} & \multicolumn{3}{c}{PRP} & \multicolumn{3}{c}{SND} \\
\cmidrule(lr){2-4}\cmidrule(lr){5-7}\cmidrule(lr){8-10}
$N$ & FFS & SSS & IDSR & FFS & SSS & IDSR & FFS & SSS & IDSR \\
\midrule
500   & 7,203 & 7,180 & \textbf{7,170} & 177,718 & \textbf{174,645} & 175,538 & 57,623 & 57,623 & \textbf{57,568} \\
1,000 & 7,200 & 7,124 & \textbf{7,114} & 213,670 & 173,758 & \textbf{173,401} & \textbf{57,332} & 57,408 & \textbf{57,332} \\
2,000 & 7,125 & 7,114 & \textbf{7,083} & 215,757 & 172,852 & \textbf{172,840} & 57,535 & \textbf{57,474} & \textbf{57,474} \\
5,000 & 7,146 & 7,167 & \textbf{7,140} & 194,016 & 174,460 & \textbf{172,725} & \textbf{57,364} & 57,464 & \textbf{57,364} \\
\bottomrule
\end{tabular}
\end{table}

The solution quality of IDSR is maintained as the scenario set grows. Its full-set cost is the lowest or tied-lowest in all nine configurations with $N\ge1{,}000$, and the only exception among the $12$ configurations is PRP at $N=500$, where the cost of SSS is $0.5\%$ lower. The cost of SSS, in contrast, is above that of IDSR on every class at $N=5{,}000$, by up to $1.0\%$, and above that of FFS on FLP and SND. A likely reason is the fixed pool of SSS, which has a prescribed size and is chosen by a greedy rule from the single-scenario solutions before any representative is selected. The more scenarios there are, the more difficult it is for such a rule to identify the few solutions that matter for the full problem. The elite set of IDSR is instead built from the solutions of the reduced problems and revised in every iteration.

The selection time of IDSR is nearly independent of $N$, whereas that of SSS grows with $N$ through its single-scenario layer. When $N$ grows tenfold, the selection time of IDSR increases by less than $40\%$. Its mixed-integer programs are reduced problems whose size does not depend on $N$, and the computations that grow with $N$ are recourse evaluations for a number of candidates that does not depend on $N$. The single-scenario layer of SSS, in contrast, requires one optimization problem per scenario, and its time grows by a factor of $21$ to $77$. On FLP, the selection time of SSS grows by a factor of about six to $16$ hours at $N=5{,}000$, of which this layer accounts for $78\%$, whereas IDSR requires $35$ minutes. On PRP and SND, the layer still accounts for the smaller part of the selection time at $N=5{,}000$, so the selection time of SSS grows less on these classes. Parallel computation on a fixed number of cores shortens this layer only by a constant factor. The ratio between the selection times of SSS and IDSR increases from $5$ to $27$ on FLP and from $14$ to $23$ on PRP, and it remains above $38$ on SND.

\subsection{Performance of the Adaptive Budget Mode}\label{sec:exp-modeb}

Finally, we examine the adaptive budget mode on the main instances. In this mode, the user specifies a target $\tau$ instead of the number of representatives. The target applies to the bound $G(R)$ of Proposition~\ref{prop:distortion} on the evaluation error $|F_\Omega(x)-F_R(x)|$ at the elite solutions, and the algorithm selects as few representatives as needed for $G(R)\le\tau|F^{\best}|$, up to the maximum $K_{\max}=50$. The target thus prescribes how accurately the reduced problem reproduces the full-set costs of the elite solutions and is not an optimality gap. For each target, Table~\ref{tab:modeb} reports the selected number of representatives $K^\star$, the attained bound $G(R)/|F^{\best}|$, the full-set cost, and the selection time. The targets range from $5\%$ to $1\%$ on FLP and PRP and from $12\%$ to $2\%$ on SND, where the bound is considerably larger.

\begin{table}[!t]
\centering
\caption{Adaptive budget mode at $N=500$ ($K_{\max}=50$), with time in seconds.}
\label{tab:modeb}
\small
\setlength{\tabcolsep}{3pt}
\begin{tabular}{ccccc@{\hspace{12pt}}ccccc@{\hspace{12pt}}ccccc}
\toprule
\multicolumn{5}{c}{FLP} & \multicolumn{5}{c}{PRP} & \multicolumn{5}{c}{SND} \\
\cmidrule(r{9pt}){1-5}\cmidrule(r{9pt}){6-10}\cmidrule{11-15}
$\tau$ & $K^\star$ & Bound & Cost & Time & $\tau$ & $K^\star$ & Bound & Cost & Time & $\tau$ & $K^\star$ & Bound & Cost & Time \\
\midrule
$5\%$ & 12 & 4.73\% & 12,595 & 2,999 & $5\%$ & 8 & 4.87\% & 353,476 & 196 & $12\%$ & 14 & 11.75\% & 128,604 & 495 \\
$4\%$ & 18 & 3.98\% & 12,645 & 3,200 & $4\%$ & 12 & 3.88\% & 351,076 & 277 & $10\%$ & 21 & 9.19\% & 127,037 & 1,047 \\
$3\%$ & 26 & 3.00\% & 12,571 & 3,153 & $3\%$ & 23 & 2.98\% & 350,431 & 380 & $8\%$ & 39 & 7.94\% & 127,345 & 2,682 \\
$2\%$ & 50 & 2.00\% & 12,549 & 3,142 & $2\%$ & 45 & 1.99\% & 348,427 & 1,311 & $5\%$ & 50 & 7.18\% & 126,483 & 3,396 \\
$1\%$ & 50 & 1.78\% & 12,595 & 3,140 & $1\%$ & 50 & 1.87\% & 348,155 & 2,162 & $2\%$ & 50 & 7.24\% & 126,483 & 3,035 \\
\bottomrule
\end{tabular}
\end{table}

A tighter target yields more representatives and a lower full-set cost at a longer selection time. On PRP, tightening the target from $5\%$ to $1\%$ increases $K^\star$ from $8$ to $50$, lowers the cost by $1.5\%$, and increases the selection time elevenfold. On SND, tightening it from $12\%$ to $5\%$ increases $K^\star$ from $14$ to $50$, lowers the cost by $1.6\%$, and increases the selection time sevenfold. Additional representatives bring the reduced problem closer to the full problem but enlarge the mixed-integer programs that have to be solved. FLP is an exception. Its costs differ by less than $0.8\%$ without a trend, and its selection time stays at about $3{,}000$ seconds for every target, which corresponds to five reduced problems at their time limit.

The number of representatives that a given accuracy requires differs strongly between the classes. A target of $5\%$ is met with $12$ representatives on FLP and with $8$ on PRP, whereas $50$ representatives attain a bound of about $7.2\%$ on SND. A prescribed number of representatives therefore corresponds to very different accuracies on different classes. When the target is not attained with $K_{\max}$ representatives, as for the target of $1\%$ on FLP and PRP and for the targets below $8\%$ on SND, the reported bound states the accuracy that is attained at the elite solutions.

For practical use, these results suggest starting with a moderate target. Since the target is not an optimality gap, a loose target does not imply a poor decision. With the loosest targets, the costs are already within $0.5\%$, $1.6\%$, and $1.9\%$ of the best known costs on FLP, PRP, and SND, respectively, and tighter targets lower them by less than $2\%$ at up to eleven times the selection time. A user can therefore begin with a loose target and tighten it or increase $K_{\max}$ only if the reported bound or cost is not satisfactory.

\section{Conclusion}\label{sec:conclusion}

We propose IDSR, an iterative decision-based scenario reduction framework for two-stage stochastic programs with large scenario sets. Its central idea is to compare scenarios through their recourse costs at a compact elite set of first-stage solutions that the algorithm discovers and refines itself, rather than over a fixed pool of solutions supplied in advance. The recourse evaluations are thereby confined to the candidates that pass screening, whose number does not depend on the number of scenarios, and all mixed-integer programs are solved on reduced problems, so the selection time grows by less than $40\%$ when the number of scenarios grows tenfold. The distance built from these evaluations carries a computable bound on the evaluation error of the reduced problem at the elite solutions, which makes an accuracy target a valid substitute for a prescribed number of representatives. In the experiments, IDSR obtains solutions within $1\%$ of the best known cost and within $3.5\%$ of a lower bound on all three problem classes at a selection time lower than that of SSS by a factor of $3.5$ to $38$. The benefit of decision information is largest for the production routing problem, where fast forward selection under a demand-space distance returns solutions more than $20\%$ more expensive in the main comparison. In adaptive budget mode, a target of $5\%$ is met with $12$ and $8$ representatives on FLP and PRP, whereas $50$ representatives attain a bound of about $7\%$ on SND.

A limitation of the framework is that its guarantee concerns the evaluation error at the elite solutions and not the optimality of the returned solution. In our experiments, an optimality gap is obtained after the reduction from the scenario assortment optimization of \citet{zhang2023}. Integrating such a lower-bounding step into the iterations would turn the accuracy guarantee into an optimality certificate and is left for future research. A second limitation is that the framework has been tested only for binary first-stage decisions. A further direction for future work is the extension to multistage stochastic programs, where scenario reduction operates on scenario trees and the elite set has to be replaced by a set of policies.

\bibliographystyle{informs2014}
\bibliography{references}

\end{document}


\RUNAUTHOR{Wang et al.}
\RUNTITLE{Iterative Decision-Based Scenario Reduction}
\ECTYPE{Online supplement to\enspace}

\ECSwitch
\renewcommand{\thealgorithm}{EC.\arabic{algorithm}}

\ECHead{Online Supplement to ``Iterative Decision-Based Scenario Reduction for Large-Scale Two-Stage Stochastic Programs''}

\section{Proof of Proposition~\MainPropRep}\label{ec:proof}

Proposition~\MainPropRep\ states that $\varepsilon_R(x)\le\|\beta\|_1G_t(R)+2\|r\|_\infty$ for every $x\in X$ with $v_x=\sum_{z\in\mathcal{E}_t}\beta_zv_z+r$, where the assignments $a(i)$ and the probabilities of the representatives in $R$ are based on $d_t$.

\begin{proof}{Proof.}
The first-stage costs cancel, so $F_\Omega(x)-F_R(x)=\sum_{i\in\Omega}p_i[v_x(i)-v_x(a(i))]$, where $v_x(i)$ is the $i$th component of $v_x$. Substituting the representation of $v_x$ gives
\[
F_\Omega(x)-F_R(x)
=\sum_{z\in\mathcal{E}_t}\beta_z[F_\Omega(z)-F_R(z)]
+\sum_{i\in\Omega}p_i[r_i-r_{a(i)}].
\]
By Proposition~\MainPropDist, the first sum is at most $\|\beta\|_1G_t(R)$ in absolute value. Since $\sum_{i\in\Omega}p_i=1$, the second sum is at most $2\|r\|_\infty$ in absolute value.\Halmos
\end{proof}

\section{Pseudocode of IDSR}\label{ec:algorithm}

Algorithm~\ref{alg:idsr} summarizes the steps of IDSR described in Section~\MainSecIDSR.

\begin{algorithm}[!ht]
\caption{Iterative decision-based scenario reduction}\label{alg:idsr}
\begin{algorithmic}[1]
\State \textbf{Input} Scenarios and probabilities, number of representatives $K$ or error target $\tau$ with $K_{\max}$, and algorithm parameters.
\State Generate the seed subsets and select the screening sample.
\State Solve the seed problems, screen the candidates, and fully evaluate the optimal solutions and the remaining candidates.
\State Initialize the archive, $x^{\best}$, $F^{\best}$, $\mathcal{E}_0$, and $(R_0,\widehat p^{\,0})$.
\For{$t=0,\ldots,T_{\max}-1$}
  \State Solve the reduced problem for $(R_t,\widehat p^{\,t})$ and collect the candidates.
  \State Screen the candidates and fully evaluate $x_{R_t}$ and the remaining candidates.
  \State Update the archive, $x^{\best}$, and $F^{\best}$.
  \State Update the elite set, admitting $x_{R_t}$, to obtain $\mathcal{E}_{t+1}$ and the distance $d_{t+1}$.
  \State Update the representatives in the selected mode to obtain $(R_{t+1},\widehat p^{\,t+1})$.
  \If{the incumbent no longer improves}
    \State \textbf{break}
  \EndIf
\EndFor
\State Solve the reduced problem for the final representatives and fully evaluate its solution.
\State Select the solved subset $R$ whose optimal solution $x_R$ has the lowest $F_\Omega(x_R)$.
\State \textbf{Output} $R$ with its probabilities, $x_R$, $F_\Omega(x_R)$, and the value of the bound.
\end{algorithmic}
\end{algorithm}

\section{Continuous First-Stage Decisions}\label{ec:continuous}

The framework does not require integer first-stage decisions. The distance, the bound, the subset update, and the screening use only recourse costs and apply to any feasible set $X$. Two components depend on the type of the first-stage variables. First, the candidates of an iteration are the feasible solutions in the solution pool of the mixed-integer solver. A reduced problem with continuous first-stage variables returns a single optimal solution, and further candidates can then be obtained from the reduced problems of neighboring subsets, for example those obtained from $R_t$ by one exchange. Second, continuous variables should be scaled to comparable ranges before $d_X$ is computed. Our experiments consider binary first-stage decisions, for which the reduced problems are the computational bottleneck.

\section{Instances and Their Generation}\label{ec:instances}

\textbf{FLP.} Instances follow the published generation rules of \citet{zhang2023} exactly. Facility and customer locations are uniform in $[0,10]^2$, each scenario places positive demand on one horizontal and one vertical strip of the square and zero demand elsewhere, transportation costs are proportional to distance, and capacities, penalties, and construction costs are randomized.

\textbf{PRP.} The first-stage decisions are modeled in the two-commodity flow formulation of \citet{baldacci2004}, and the second-stage decisions follow \citet{adulyasak2015}. Demand scenarios reproduce the empirical law of the published scenario set, under which the demand of a customer in a period is zero with probability one half and otherwise a multiple of its base demand. The scaling experiments use a reduced instance with $5$ periods to keep the computation times of all methods manageable for the largest scenario sets.

\textbf{SND.} Capacities and fixed charges are scaled to aggregate demand. Scenario demands follow a common factor model with within-group correlation $0.5$, in which commodities originating in the same region share a common factor. The coefficient of variation of the demands is $0.8$ in the instance of the main comparison and $0.3$ in the instance of the scaling experiments.

\section{Comparison with Direct Decomposition Methods}\label{ec:direct}

An alternative to scenario reduction is to solve the full-scenario model directly by decomposition. Table~\ref{tab:direct} compares IDSR with progressive hedging (PH) \citep{rockafellar1991} and the consensus-fixing heuristic (CF) of \citet{pisinger2026} on a facility location instance with $50$ facilities and $75$ customers as $N$ grows from $50$ to $500$. Since PH and CF return a first-stage solution and no representatives, the methods are compared by the full-set cost of the returned solution and by the total run time. For IDSR, the number of representatives is $5\%$ of the number of scenarios, and the run time includes the solution of the final reduced problem.

\begin{table}[!h]
\centering
\caption{Full-set cost and run time of direct decomposition methods and IDSR on a facility location instance.}
\label{tab:direct}
\small
\begin{tabular}{ccccccc}
\toprule
 & \multicolumn{2}{c}{PH} & \multicolumn{2}{c}{CF} & \multicolumn{2}{c}{IDSR} \\
\cmidrule(lr){2-3}\cmidrule(lr){4-5}\cmidrule(lr){6-7}
$N$ & Full-set cost & Run time (s) & Full-set cost & Run time (s) & Full-set cost & Run time (s) \\
\midrule
50  & 881 & 38 & 881 & 123 & 819 & 29 \\
100 & 1,475 & 586 & 1,642 & 304 & 1,412 & 47 \\
200 & 1,797 & 5,578 & 2,216 & 979 & 1,796 & 191 \\
300 & 2,090 & 5,982 & 2,634 & 2,043 & 2,090 & 309 \\
400 & 3,315 & 4,211 & 3,315 & 3,060 & 2,358 & 541 \\
500 & 3,204 & 5,994 & 2,851 & 4,684 & 2,403 & 680 \\
\bottomrule
\end{tabular}
\end{table}

The full-set cost of IDSR is the lowest or tied-lowest at every scenario count. For the two smallest scenario sets, its cost is $4\%$ to $7\%$ below that of the better decomposition method, for the two intermediate ones it is within $0.1\%$ of the cost of PH, and for the two largest ones it is $16\%$ to $29\%$ below that of the better decomposition method. The difference in solution quality arises from the way the two approaches reach a first-stage solution. PH and CF are heuristics that enforce consensus between scenario subproblems, and the quality of their solutions depends on whether this consensus is reached before the method terminates. In contrast, IDSR applies an exact solver to the reduced problem, and the decision-based distance retains those scenarios that matter for the first-stage decision, so that the solution of a problem with $5\%$ of the scenarios is at least as good as a heuristic solution of the full model.

The advantage in run time is more pronounced. For scenario sets with at least $100$ scenarios, IDSR requires between $15\%$ and $20\%$ of the run time of the faster decomposition method and between $3\%$ and $13\%$ of the run time of PH, and the absolute difference to the faster method widens with $N$. Both decomposition methods solve subproblems for all scenarios in every iteration, so their effort grows at least linearly with $N$, and PH requires more than an hour from $200$ scenarios on and returns considerably more expensive solutions for the largest scenario sets, which indicates that it no longer converges within this time. In contrast, IDSR never solves the full-scenario model. Its mixed-integer programs are reduced problems with $5\%$ of the scenarios, and the remaining computations that grow with $N$ are the recourse evaluations used to select the representatives, which are linear programs solved in parallel.

\section{Parameter Settings}\label{ec:parameters}

The parameters of IDSR are kept fixed for all problem classes and instances. In the elite set update, the relative cost tolerance is $\delta=0.02$, the elite set contains at most $M=60$ solutions, the estimate $\widehat L$ is inflated by $\eta=0.2$, and the novelty tolerance is $\varepsilon_r=10^{-3}$. In the update of the representatives, the acceptance threshold is $\varepsilon_G=10^{-6}|F^{\best}|$. The screening sample contains $10\%$ of the scenarios and at most $500$ scenarios. It is divided into three nested stages with elimination margins of $3\%$, $2\%$, and $1\%$, and at least three candidates are retained after every stage. Up to $25$ candidates are collected from each reduced problem. The iterations stop when the relative improvement of $F^{\best}$ does not exceed $\nu=10^{-3}$ in two consecutive iterations, or after $T_{\max}=5$ iterations. In adaptive budget mode, the maximum number of representatives is $K_{\max}=50$ and the error targets are $\tau\in\{5\%,4\%,3\%,2\%,1\%\}$ on FLP and PRP and $\tau\in\{12\%,10\%,8\%,5\%,2\%\}$ on SND. The reduced problem of every iteration has a time limit of $600$ seconds, and a prespecified separation threshold is used when no positive estimate $\widehat L$ is available.

\section{Sensitivity Analysis}\label{ec:sensitivity}

We examine the sensitivity of the results to the elite set limit $M$, the number of candidates collected from each reduced problem, and the iteration limit $T_{\max}$. Each parameter is varied in turn while the other parameters keep the values of Section~\ref{ec:parameters}. The analysis uses the scaling instances at $N=1{,}000$ and $K=20$. For the iteration limit, the rule that stops the iterations when the incumbent no longer improves is disabled, so that exactly $T_{\max}$ iterations are performed. Table~\ref{tab:sensitivity} reports the full-set costs and the selection times, where the default value of each parameter is marked with an asterisk.

\begin{table}[!h]
\centering
\caption{Sensitivity to the parameters of IDSR at $N=1{,}000$ and $K=20$.}
\label{tab:sensitivity}
\small
\begin{tabular}{cccccccc}
\toprule
 & & \multicolumn{3}{c}{Full-set cost} & \multicolumn{3}{c}{Selection time (s)} \\
\cmidrule(lr){3-5}\cmidrule(lr){6-8}
Parameter & Value & FLP & PRP & SND & FLP & PRP & SND \\
\midrule
\multirow{4}{*}{Elite set limit $M$}
 & $15$       & 7,145 & 175,986 & 57,368 & 2,207 & 362 & 197 \\
 & $30$       & 7,114 & 174,643 & 57,332 & 2,080 & 354 & 192 \\
 & $60^{*}$   & 7,114 & 173,401 & 57,332 & 2,040 & 348 & 190 \\
 & $120$      & 7,114 & 173,401 & 57,332 & 2,122 & 352 & 189 \\
\midrule
\multirow{4}{*}{\shortstack[l]{Candidates per\\reduced problem}}
 & $5$        & 7,218 & 177,126 & 57,508 & 834 & 337 & 119 \\
 & $10$       & 7,137 & 174,324 & 57,379 & 1,567 & 339 & 155 \\
 & $25^{*}$   & 7,114 & 173,401 & 57,332 & 2,040 & 348 & 190 \\
 & $50$       & 7,110 & 173,277 & 57,332 & 2,470 & 363 & 208 \\
\midrule
\multirow{4}{*}{Iteration limit $T_{\max}$}
 & $1$        & 7,172 & 175,684 & 57,368 & 850 & 340 & 134 \\
 & $3$        & 7,150 & 174,812 & 57,332 & 1,361 & 365 & 168 \\
 & $5^{*}$    & 7,114 & 173,401 & 57,332 & 2,040 & 348 & 190 \\
 & $10$       & 7,114 & 173,401 & 57,332 & 3,523 & 429 & 409 \\
\bottomrule
\end{tabular}
\end{table}

All three parameters determine how much decision information enters the elite set, and they affect the cost in the same direction with diminishing returns. The elite set limit matters only when it binds. With $M=15$, the cost increases by $0.4\%$ on FLP, $1.5\%$ on PRP, and $0.1\%$ on SND, because elite solutions that contribute to the scenario distance are removed. With $M=30$, the cost is still $0.7\%$ higher on PRP, and for $M\ge60$ it is unchanged, which indicates that the default limit is not binding. The number of candidates has the largest effect. With $5$ candidates, the cost is $1.5\%$, $2.1\%$, and $0.3\%$ above the default cost, with $10$ candidates still $0.3\%$, $0.5\%$, and $0.1\%$ above it, whereas $50$ candidates lower it by at most $0.1\%$. Few candidates leave the distance based on little information, and beyond $25$ candidates the additional solutions are largely redundant and rejected by the separation and novelty criteria. The cost also decreases with the number of iterations on all three classes, from $0.8\%$, $1.3\%$, and $0.1\%$ above the default cost after one iteration to at most $0.8\%$ after three, and it does not change between five and ten iterations. The iterative refinement of the elite set and the representatives thus improves the solution on every class, and five iterations are sufficient on these instances.

The selection time is governed by the number of candidates and the number of iterations. On FLP, it triples between $5$ and $50$ candidates, because every candidate that remains after screening is evaluated on the full scenario set, and it grows by about $300$ seconds per iteration. On PRP and SND, the time grows by only about $10$ and $30$ seconds per iteration, because the initialization accounts for most of the time. The default values lie where a further increase of a parameter changes the cost by less than $0.1\%$ while the selection time increases in almost all cases, which supports their choice.

\section{Full-Set Cost as a Function of the Number of Representatives}\label{ec:figure}

\begin{figure}[!h]
\FIGURE
{\centering\includegraphics[width=0.78\textwidth]{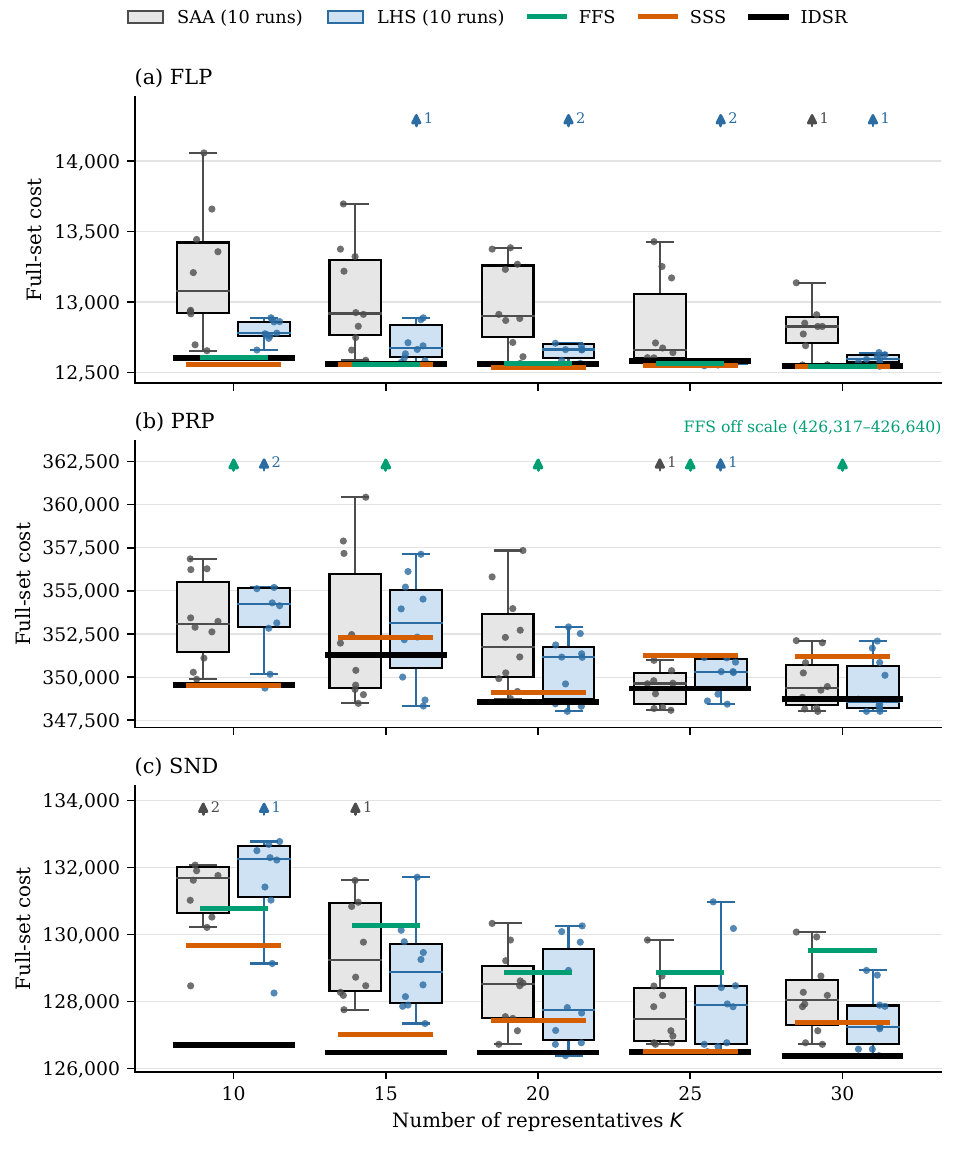}}
{Full-set cost versus the number of representatives at $N=500$.\label{fig:costk}}
{An arrow with a number marks replications above the upper whisker, which are not shown individually. The costs of FFS on PRP lie outside the plotted range.}
\end{figure}

Figure~\ref{fig:costk} plots the full-set costs of Table~\MainTabMain\ as a function of $K$. The $10$ replications of SAA and LHS are shown as box plots.

\section{Selection Times in the Scaling Experiment}\label{ec:scalingtime}

Table~\ref{tab:scalingtime} lists the selection times that are plotted in Figure~\MainFigScale. For SSS, the time of the single-scenario layer, which is part of its selection time, is given in parentheses.

\begin{table}[!h]
\centering
\caption{Selection time in seconds versus the number of scenarios at $K=20$.}
\label{tab:scalingtime}
\small
\begin{tabular}{ccccccc}
\toprule
 & \multicolumn{2}{c}{FLP} & \multicolumn{2}{c}{PRP} & \multicolumn{2}{c}{SND} \\
\cmidrule(lr){2-3}\cmidrule(lr){4-5}\cmidrule(lr){6-7}
$N$ & SSS & IDSR & SSS & IDSR & SSS & IDSR \\
\midrule
500   & 9,879 (575) & 1,888 & 5,156 (132) & 366 & 7,953 (44) & 173 \\
1,000 & 11,836 (1,988) & 2,040 & 7,532 (275) & 348 & 7,363 (97) & 190 \\
2,000 & 17,841 (7,536) & 2,010 & 6,561 (687) & 356 & 11,930 (262) & 218 \\
5,000 & 56,898 (44,261) & 2,128 & 9,267 (2,738) & 398 & 9,980 (1,019) & 236 \\
\bottomrule
\end{tabular}
\end{table}

\bibliographystyle{informs2014}
\bibliography{references}